\documentclass{amsart}
\usepackage{amssymb}
\usepackage{graphics}
\usepackage{amsmath} 
\usepackage{tikz}
\usepackage{graphicx,subcaption}
\usetikzlibrary {positioning}

\theoremstyle{plain}

\def    \R  {{\Bbb R}}
\def    \Z  {{\Bbb Z}}

\def    \ind  {{\operatorname{ind}}}
\def    \Tilde  {\widetilde}
\def    \ker  {{\operatorname{ker}}}
\def    \coker  {{\operatorname{coker}}}

\def    \CP {{\Bbb {CP}}}

\def    \C  {{\Bbb C}}
\def    \N  {{\Bbb N}}

\newtheorem*{theorem 1}{Theorem 1}
\def    \Tilde  {\widetilde}

\numberwithin{equation}{section}

\newtheorem{proposition}[equation]{Proposition}
\newtheorem{theorem}{Theorem}
\Huge
\newtheorem{lemma}[equation]{Lemma}

\theoremstyle{definition}
\newtheorem{remark}[equation]{Remark}

\begin{document}

\title[Hamiltonian $S^1$-manifolds]{Implications of the first Chern class for certain Hamiltonian $S^1$-manifolds}

\author{Hui Li} 
\address{School of mathematical Sciences\\
        Soochow University\\
        Suzhou, 215006, China.}
      \email{hui.li@suda.edu.cn}

\thanks{2020 classification. 53D05, 53D20, 19K56, 55N10, 57R20}
\keywords{Symplectic manifold, Hamiltonian circle action, index theory, integral cohomology ring, Chern classes.}

\begin{abstract}
In this paper, through certain Chern number equalities obtained from index theories, 
for a compact symplectic manifold equipped with a Hamiltonian circle action with minimal number of isolated fixed points, we discuss the implication of the first Chern class to the integral cohomology ring and the total Chern class of the manifold. The current method does not rely on the explicit way how the circle acts, it only involves going from global invariant to global  invariants. The arguments are direct, short and interesting.
\end{abstract}

\maketitle

\section{introduction}

The first Chern class of an almost complex manifold is an important topological invariant. It links to complex line bundles over the manifold and to geometric quantization. Especially for K\"ahler manifolds, in certain cases, the first Chern class of a manifold can determine its biholomorphism type. In this paper, we link the first Chern class of an almost complex or symplectic manifold to the index theory by Hirzebruch, Atiyah and Singer. 
When there is a group action on the manifold preserving the almost complex or symplectic structure,
there are equivariant versions of the index theory, and they play important roles in deriving ordinary theories on these manifolds. In this paper, we mainly consider $S^1$-actions on such manifolds. We use {\it almost complex $S^1$-manifolds} or {\it symplectic $S^1$-manifolds} to call such manifolds with the $S^1$-action preserving the almost complex or symplectic structure.

 {\it  Hamiltonian $S^1$-manifolds} is an important subclass in the class of symplectic $S^1$-manifolds, namely the symplectic $S^1$-actions  are Hamiltonian. Let $(M, \omega)$ be a Hamiltonian $S^1$-manifold, if $M$ is compact, then the $S^1$-action has at least 2 fixed points, lying on the minimum and maximum of the moment map; if $\dim(M)=2n$, then the $S^1$-action has at least $n+1$ fixed points. An important case is when $M$ is compact, 
$\dim(M)=2n$ and the fixed point set of the $S^1$-action consists of exactly $n+1$ isolated points. If so, we call 
$M$ a compact {\it Hamiltonian $S^1$-manifold with minimal isolated fixed points}.
In this case, $M$ is a rational complex projective space --- it is either a true complex projective space, or is a {\it fake complex projective space} which means that it has the same Betti number as $\CP^n$ but is different from $\CP^n$. This case also relates to the generally still open classical Petrie's conjecture: If a homotopy complex projective space admits a nontrivial $S^1$-action, then its total Pontryagin class is isomorphic to that of $\CP^n$.  The study of compact Hamiltonian $S^1$-manifolds with minimal isolated fixed points closely relates to the study of the above mentioned problems in other categories,  it opens special and new perspectives and provides insights for the study of related problems in related areas. Relatively new works for the mentioned case in Hamiltonian geometry include (\cite{T, M, GS, JT, L1, L2,  L3}).

One main concern of our study of compact Hamiltonian $S^1$-manifolds with minimal isolated fixed points is that if we can classify the integral cohomology ring and the total Chern class of the manifold, and if we can determine the sets of weights of the $S^1$-action at all the fixed points. Here the set of weights at a fixed point $P$ on a symplectic $S^1$-manifold $(M, \omega)$ of dimension $2n$ is the set of integers $\{w_1, w_2, \cdots, w_n\}$ given by the linear $S^1$-action below on a small neighborhood of $T_PM\cong \C^n$ which is equivariantly symplectomorphic to a neighborhood of $P$ in $M$:
$$\lambda\cdot (z_1, z_2, \cdots, z_n) = (\lambda^{w_1}z_1, \lambda^{w_2}z_2,  \cdots, \lambda^{w_n} z_n), \,\,\,\forall \,\,\, \lambda\in S^1.$$
The largest positive weight at all the fixed points is called the {\it largest weight on $M$}.
There are also works on studying the diffeomorphism or symplectomorphism types of such manifolds. In these studies, classifying the sets of weights at the fixed points is hard when the dimension of the manifold is large; and generally the classification of the integral cohomology ring and total Chern class of the manifold relies on the classification of the weights at the fixed points. 

In this work, we make a new observation which is without working on the local information --- the sets of weights at the fixed points, for important cases which we know examples, we use the first Chern class of the manifold to directly determine the integral cohomology ring and/or the total Chern class of the manifold.  This method comes from certain Chern number equalities given by index theory in several independant works (\cite{S, LP2, LW, NR, Sa96, Sa93}). From the Chern number equalities, getting the Chern classes themselves, we need to know the integral cohomology ring of the manifold. Using the current method alone has its limitations. On one hand, the work in \cite{S} by Sabatini concerns the Chern number $c_1^n[M]$, which is very useful in determining the integral cohomology ring $H^*(M; \Z)$, but  \cite{S} shows that only for  large first Chern classes, we have explicit formulas for $c_1^n[M]$. On the other hand, the Chern number equalities we can get explicitly from index theories are limited, so we can only obtain the total Chern class of the manifold in relatively low dimensions, $\dim(M)\leq 10$. In the cases when the first Chern class of the manifold is large, using the current method, we can completely determine the integral cohomology ring of the manifold (Theorems~\ref{n+1} and \ref{n}). 
Previous works in Hamiltonian geometry show that if we work on the local information --- the sets of weights at the fixed points, we may get more results; but working on the sets of weights at the fixed points can be very sophisticated. In this short note, we do not use and work explicitly on the sets of weights, but emphasize on displaying the direct determination of the first Chern class to the integral cohomology ring and the total Chern class of the manifold. The arguments of the method are short, straightforward and interesting.

By Lemmas~\ref{cohgroup} and \ref{range}, if $(M, \omega)$ is a compact Hamiltonian $S^1$-manifold of dimension $2n$ with $n+1$ isolated fixed points, then $H^2(M; \Z)=\Z$, so we can scale the symplectic class
$[\omega]$ to be primitive integral. Then the first Chern class of $M$ can be written
$$c_1(M) = k[\omega] \,\,\,\mbox{ with $k\in\{1, 2, \cdots, n+1\}$}.$$

We know a $10$-dimensional example of compact Hamiltonian $S^1$-manifold with $6$ isolated fixed points.
It is a coadjoint orbit of the exceptional Lie group $G_2$, denoted $\mathcal O$, and $c_1(\mathcal O)=3[\omega]$, with $[\omega]$ being a primitive integral symplectic class, see \cite{L2}. But we do not know if 
$c_1 = 3[\omega]$ implies only one integral cohomology ring structure, that of $\mathcal O$ (see \cite[Remark 5.13]{L2}). In \cite{L2}, for the case when the largest weight is $5$, we show that $c_1 = 3[\omega]$ implies that there is indeed only one integral cohomology ring structure and only one total Chern class, those of $\mathcal O$; for more general case,  with hypotheses on the largest weight, we obtain only one integral cohomology ring structure and only one total Chern class, those of $\mathcal O$  (\cite[Theorem 4]{L2}). In this paper, using only the first Chern class, with a restriction on the generator of the top cohomology group of the manifold,  or equivalently, a restriction on the symplectic volume of the manifold, we obtain the following result.  
 
\begin{theorem}\label{G2ring+chern}
Let $(M, \omega)$ be a compact Hamiltonian $S^1$-manifold of dimension 10
with $6$ isolated fixed points. Assume $[\omega]\in H^2(M; \Z)$ is a primitive integral class
and $c_1(M)=3[\omega]$. If a generator of the top cohomology group $H^{10}(M; \Z)$ is
$$\frac{[\omega]^5}{18}\,\,\,\,    \Big(i.e., \int_M [\omega]^5 = 18\Big),$$
then the following $(1)$ and $(2)$ hold:
\begin{enumerate}
\item the integral cohomology ring $H^*(M; \Z)$ is generated by the following classes:
$$1,\,\, [\omega], \,\, \frac{[\omega]^2}{3},\,\, \frac{[\omega]^3}{6}, \,\, \frac{[\omega]^4}{18}, \,\, \frac{[\omega]^5}{18},\,\,\,\, \mbox{and}$$
\item  the total Chern class of $M$ is
$$c(M) = 1 + 3\alpha_1 + 13 \alpha_2 + 22 \alpha_3 + 30 \alpha_4 + 6 \alpha_5,$$
where the $\alpha_i$'s are the generators in $(1)$ with $\deg(\alpha_i)=2i$ for $0\leq 2i\leq 10$.
\end{enumerate}
These integral cohomology ring and total Chern class of $M$ are isomorphic to those of the coadjoint orbit $\mathcal O$ of $G_2$.
\end{theorem}

More well known families of examples of compact Hamiltonian $S^1$-manifolds of dimension $2n$ with minimal isolated fixed points are $\CP^n$ for any $n\geq 0$, and $\Tilde G_2(\R^{n+2})$ for $n\geq 3$ odd, see \cite{L1}. Here $\Tilde G_2(\R^{n+2})$ is the Grassmannian of oriented $2$-planes in $\R^{n+2}$, it is also a quardratic hypersurface in $\CP^{n+1}$. We have $c_1(\CP^n)=(n+1)[\omega]$ and $c_1(\Tilde G_2(\R^{n+2})) = n[\omega]$ for a primitive integral symplectic class $[\omega]$ on the corresponding manifold.  In the K\"ahler category, by Kobayashi and Ochiai  (\cite{KO}), compact smooth K\"ahler manifolds with large first Chern classes as $c_1=(n+1)[\omega]$ and $c_1 = n[\omega]$ for a positive $(1, 1)$-form $\omega$ are respectively biholomorphic to $\CP^n$ and to  $\Tilde G_2(\R^{n+2})$. Hattori considers compact almost complex $S^1$-manifolds with large first Chern classes (\cite{H}). The author of this paper studies compact Hamiltonian $S^1$-manifolds with large first Chern classes in \cite{L1}. With removing the weight information of the circle action, combining Theorems 1 and 2, and Theorems 1 and 3 in \cite{L1}, we have the following results. 

\begin{theorem}\label{n+1}
Let $(M, \omega)$ be a compact Hamiltonian $S^1$-manifold of dimension $2n$ with $n+1$ isolated fixed points.
Assume $x=[\omega]\in H^2(M; \Z)$ is a primitive integral class and $c_1(M) = (n+1)x$. Then 
\begin{enumerate}
\item $H^*(M;\Z) = \Z[x]/x^{n+1}$ as a ring, and
\item the total Chern class of $M$ is $c(M) = (1+x)^{n+1}$.
\end{enumerate}
These $H^*(M; \Z)$ and $c(M)$ are isomorphic to those of $\CP^n$.
\end{theorem}

\begin{theorem}\label{n}
Let $(M, \omega)$ be a compact Hamiltonian $S^1$-manifold of dimension $2n$ with $n+1$ isolated fixed points.
Assume $x=[\omega]\in H^2(M; \Z)$ is a primitive integral class and $c_1(M) = nx$. 
Then $n\geq 3$ is odd,  
\begin{enumerate}
\item $H^*(M;\Z) = \Z(x, y)/(x^{n+1}, 2y-x^{\frac{n+1}{2}})$ as a ring, where $\deg(y) = n+1$, and
\item the total Chern class of $M$ is $c(M) = \frac{(1+x)^{n+2}}{1+2x}$.
\end{enumerate}
These $H^*(M; \Z)$ and $c(M)$ are isomorphic to those of $\Tilde G_2(\R^{n+2})$.
\end{theorem}

The proofs of these results in \cite{L1} use deeply the sets of weights at the fixed points. In this paper, without using the sets of weights, using solely the first Chern class, we give direct and short proofs of the $(1)$'s in any dimension, and the $(2)$'s for $\dim(M)\leq 10$ in Theorems~\ref{n+1} and \ref{n}.

We also comment on dimensions 2, 4, 6 and 8 using the current method.

The significance of the current method and arguments is that, even without knowing the explicit way how the circle acts, with only the presence of a circle action, we can still gain  important topological and geometric information of the manifold solely from global invariant, the first Chern class of the manifold.

\section{The indices of complex vector bundles over almost complex manifolds, the Hilbert polynomial, and the Chern numbers}

Let $(M, J)$ be an almost complex manifold of real dimension $2n$ with almost complex structure $J$, and let $K(M)$ be the abelian group associated to the semigroup of isomorphism classes of complex vector bundles over $M$. With the direct sum and tensor product operation, $K(M)$ becomes a ring, called the K-theory ring of $M$. Let 
$$\ind\colon K(M) \to K(\mbox{pt}) \cong \Z$$
be the index homomorphism. By the Atiyah-Singer formula, 
$$\ind (V) = \mbox{Ch}(V) \mathcal T [M],  \,\,\,\forall \,\,\, V\in K(M),$$ 
where $\mbox{Ch}(V)$ is the Chern character of $V$, $\mathcal T$ is the total Todd class of $M$, which is a sum of rational combination of the Chern classes of $M$,  and $\alpha [M]$ denotes the cohomology class $\alpha$ pairing with the homology class $[M]$, we also use the notation $\int_M \alpha$ for this pairing. Let
\begin{equation}\label{tchern}
c(M) = \prod_{i=1}^n (1+x_i) = 1+ \sum_{i=1}^n \sigma_i (x_1, x_2, \cdots, x_n)=1+ \sum_{i=1}^n c_i
\end{equation}
be the total Chern class of $M$, where $\sigma_i(x_1, \cdots, x_n)$ is the $i$-th elementary symmetric polynomial in $x_1, \cdots, x_n$.  We will use either $c_i(M)$ or simply $c_i$ to denote the $i$-th Chern class of a manifold.
Then the total Todd class of $M$ is
$$\mathcal T =  \prod_{i=1}^n \frac{x_i}{1-e^{-x_i}} = \sum_{i\geq 0} T_i = 1 + \frac{c_1}{2} + \frac{c_1^2+c_2}{12} + \frac{c_1c_2}{24} + \frac{-c_1^4+4c_1^2c_2+3c_2^2+c_1c_3-c_4}{720}$$
$$ + \cdots.$$

Let $\pi\colon H^2(M; \Z) \to H^2(M; \Z)/\mbox{torsion}$ be the projection. Assume $c_1(M)$ is not torsion, and let $k_0$ be the largest integer such that $\pi (c_1(M)) = k_0 \pi(\eta)$  for some class $\eta\in H^2(M; \Z)$ (different choices of $\eta$ differ by torsion elements).  We use $e^{2\pi i k\eta}$ to denote  the complex line bundle over $M$ with first Chern class $k\eta$. Let
$$H(k)=\ind (e^{2\pi i k\eta}) = \Big(\sum_{j\geq 0}\frac{(k\eta)^j}{j!}\Big)\mathcal T[M]=\sum_{j=0}^n \Big(\frac{c_1^jT_{n-j}}{k_0^j j!}[M]\Big) k^j.$$            
 The polynomial
\begin{equation}\label{Hilbert}
H(z) = \sum_{j=0}^n a_j z^j = \sum_{j=0}^n \Big(\frac{c_1^jT_{n-j}}{k_0^j j!}[M] \Big) z^j, \,\,\, z\in\C
\end{equation}
is called the {\it Hilbert polynomial of $(M, J)$}  (see \cite{S}). By the expression of $\mathcal T$, we can write the followig few terms of the $a_j$'s:
$$a_n = \frac{1}{k_0^n n!} c_1^n[M],\,\,\, a_{n-1} = \frac{1}{2k_0^{n-1} (n-1)!}c_1^n[M],$$
$$a_{n-2} = \frac{1}{12k_0^{n-2}(n-2)!}\big(c_1^n + c_1^{n-2}c_2\big)[M],\,\,\, \cdots,\,\,\, a_0 = T_n[M] = \mbox{Todd}(M),$$
where $T_n[M]$ is called the {\it Todd genus of $M$}.

If there is an $S^1$-action on the almost complex manifold $(M, J)$ preserving the almost complex structure $J$, and the $S^1$-action can be lifted to the complex line bundle whose first Chern class is $\eta$, then $\eta$ can be extended to an equivariant cohomology class $\Tilde\eta$ on $M$. We also have the notion of equivariant indices of $S^1$-complex vector bundles. In \cite{S}, Sabatini uses equivariant complex line bundles and equivariant cohomology classes to study the roots of the Hilbert polynomial $H(z)$, and for cases of relatively large $k_0$ above, she gives the expression of $H(z)$ in terms of these roots.   In these cases, we can at least write out the Chern numbers $c_1^n[M]$ and $c_1^{n-2}c_2[M]$. This method may allow us to write more Chern number relations, but if we use Propositions~\ref{K} and \ref{chern} below together,  it can be more useful to obtain more Chern number relations.  For completeness of this article, we will give simple proofs on obtaining the Chern numbers $c_1^n[M]$ and $c_1^{n-2}c_2[M]$ using the Hilbert polynomial  following \cite{S}.

\section{The Hirzebruch $\chi_y$-genus and  the Chern numbers}

The Hirzebruch $\chi_y$-genus was first introduced by Hirzebruch for projective manifolds (\cite{Hi}). Later the Atiyah-Singer index theorem implies that it also holds for complex and almost complex manifolds (\cite{AS}).
Let $(M, J)$ be a compact connected almost complex manifold of dimension $2n$ with almost complex structure 
$J$. Choosing an almost Hermitian metric on $M$ allows us to define the formal adjoint operator 
$\bar \partial^*= -*\bar\partial\, *$ of the $\bar\partial$ operator. Then for each $0\leq p\leq n$, we have the elliptic differential operator:
$$\bar\partial +\bar \partial^*\colon \bigoplus_{\mbox{q even}} \Omega^{p, q}(M) \to \bigoplus_{\mbox{q odd}} \Omega^{p, q}(M).$$
The index of this operator is denoted as 
$$\chi^p(M)=\dim_{\C}\ker(\bar\partial +\bar \partial^*)-\dim_{\C}\coker(\bar\partial +\bar \partial^*),$$ and {\it the Hirzebruch $\chi_y (M)$ genus} is defined as
$$\chi_y (M) = \sum_{p=0}^n \chi^p(M) y^p.$$
Let the total Chern class of $M$ be as in (\ref{tchern}).
By the general form of the Riemann-Roch Hirzebruch theorem, 
$$\chi_y (M) = \int_M \prod_{i=1}^n \frac{x_i(1+ye^{-x_i})}{1-e^{-x_i}}.$$
From the Hirzebruch $\chi_y (M)$-genus, we obtain 3 important invariants:  $\chi_y (M)|_{y=-1}$ is the Euler characteristic of $M$,  $\chi_y (M)|_{y=0}=\chi^0(M)$ is the Todd genus of $M$, and  $\chi_y (M)|_{y=1}$ is the signature of $M$.

Note that  $\chi_y (M)|_{y=-1}$ is the constant term in the Taylor expansion of $\chi_y (M)$ at $y = -1$. Several independant works consider the expansion of the right hand side of $\chi_y (M)$ above at $y=-1$, and give 
explicit formulas for the first few coefficients  in terms of the Chern numbers of $M$. As $n$ increases, the other coefficients become very complicated.

\begin{proposition}\label{K}\cite{NR, LW, Sa93, Sa96, LP2}
Let $(M, J)$ be a compact connected almost complex manifold of real dimension $2n$, and $\chi _y(M)$ be its Hirzebruch genus.
We can express $\chi _y(M)$ at $y=-1:$
$$\chi _y(M) = \int_M \prod_{i=1}^n\frac{x_i(1+ye^{-x_i})}{1-e^{-x_i}} = \sum_{j=0}^n K_j(M)\cdot (y+1)^j.$$
Then any $K_{2i+1}$ is a linear combination of $K_{2j}$ for $0\leq 2j\leq 2i$, and the first few terms of $K_{2i}$ are given by
$$K_0(M)=c_n[M],$$
$$12\cdot K_2(M) = \Big(\frac{n(3n-5)}{2}c_n + c_1 c_{n-1}\Big)[M],$$
and
$$5760\cdot K_4(M) = \Big(n(15n^3 - 150n^2 +485n-502)c_n +4(15n^2 -85n +108)c_1c_{n-1}$$
$$ +8(c_1^2 + 3c_2)c_{n-2} -8(c_1^3 -3c_1c_2 + 3c_3)c_{n-3} \Big)[M].$$
\end{proposition}

Now let the circle group $S^1$ act on $(M, J)$ preserving $J$. In \cite{LP1}, Li proves the following result:
\begin{theorem}\label{Li}\cite{LP1}
Let $(M, J)$ be a compact connected almost complex $S^1$-manifold of real dimension $2n$ with nonempty and only isolated fixed points. Let $N_i$ be the number of fixed points with exactly $i$ negative weights. Then
$$\chi _y(M) = \sum_{i=0}^n N_i (-y)^i = \sum_{i=0}^n N_i (-y)^{n-i}.$$ 
\end{theorem}

In the following part, we consider compact symplectic manifolds of dimension $2n$, and Hamiltonian $S^1$-actions on the symplectic manifolds with minimal number of isolated fixed points.  With the results above, we can prove the following proposition.

\begin{proposition}\label{chern}
Let $(M, \omega)$ be a compact Hamiltonian $S^1$-manifold of dimension $2n$ with $n+1$ isolated fixed points.
Then we have the Chern number equalities
$$c_n [M] = n+1,$$
$$c_1c_{n-1} [M] = \frac{1}{2}n (n+1)^2,$$
and
$$\Big(8(c_1^2+3c_2)c_{n-2}-8(c_1^3-3c_1c_2+3c_3)c_{n-3}\Big)[M]$$
$$=5760\sum_{i=4}^n {i \choose 4} - n(n+1)(45n^3-290n^2+531n -286).$$
\end{proposition}

\begin{proof}
Since $M$ is compact and symplectic, the even Betti numbers $b_{2i}(M)\geq 1$ for all $0\leq 2i\leq 2n$. The fact that the $S^1$-action is Hamiltonian with $n+1$ fixed points implies that the number of fixed points with $i$ negative weights 
$$N_i = 1 \,\,\,\mbox{for each $0\leq i \leq n$}.$$
By Theorem~\ref{Li} and Proposition~\ref{K}, we have
$$\chi _y(M) = \sum_{i=0}^n (-y)^i =  \sum_{j=0}^n K_j(M)\cdot (y+1)^j.$$ 
Using 
$$K_j(M) = \frac{\Big( \sum_{i=0}^n (-y)^i \Big)^{(j)}}{j!} |_{y=-1},$$
we get
$$K_0(M) =n+1, \,\, K_2(M) =\sum_{i=2}^n {i \choose 2}, \,\, \,\mbox{and}\,\,\, K_4(M)=\sum_{i=4}^n {i \choose 4}.$$
Comparing with the $K_0(M)$, $K_2(M)$ and $K_4(M)$ in Proposition~\ref{K}, we obtain the claims.  
\end{proof}

\section{Implications of the first Chern class for certain Hamiltonian $S^1$-manifolds}

In this section, we prove the main results stated in the introduction, using Sections 2 and 3.

First, we have two basic facts as follows.
\begin{lemma}\label{cohgroup}\cite{L1}
Let $(M, \omega)$ be a compact Hamiltonian $S^1$-manifold of dimension $2n$ with $n+1$ isolated fixed points. Then 
$$H^{2i}(M; \Z) = \Z,\,\,\,\mbox{and}\,\,\, H^{2i-1}(M; \Z)=0, \,\,\, \forall \,\,\, 0\leq 2i\leq 2n.$$
\end{lemma}

\begin{lemma}\label{range}\cite{L1, L2}
Let $(M, \omega)$ be a compact Hamiltonian $S^1$-manifold with isolated fixed points. Assume $H^2(M; \Z)=\Z$ and $[\omega]$ is a primitive integral class. Then
$$c_1(M) = k[\omega] \,\,\,\mbox{with $k\in\{1, 2, \cdots, n+1\}$}.$$
\end{lemma}

\medskip

\subsection{When $\dim(M)=10$ and $c_1(M)=3[\omega]$}

\

\

In this part,  we prove Theorem~\ref{G2ring+chern}.

First, we can derive  Proposition~\ref{hil}  from \cite[Proposition 5.4]{S}, here we give a simple proof. Note that
in Proposition~\ref{hil}, we do not restrict to minimal number of isolated fixed points.

\begin{proposition}\label{hil}
Let $(M, \omega)$ be a compact connected Hamiltonian $S^1$-manifold of dimension 10
with isolated fixed points. Assume $H^2(M; \Z)=\Z$ and $[\omega]\in H^2(M; \Z)$ is a primitive integral class.
If $c_1(M)=3[\omega]$,
then
$$c_1^5[M] =\frac{3^4 \cdot 4\cdot 5!}{9-4a},\,\,\,\mbox{and}\,\,\,  c_1^3 c_2[M] = 3^2\cdot 12\cdot 3!\Big(\frac{20+9-4a}{9-4a}\Big),$$
where $a\in\R$ and $a\neq \frac{9}{4}$.
\end{proposition}

\begin{proof}
By (\ref{Hilbert}), the Hilbert polynomial of $M$ is
$$H(z)=\sum_{j=0}^5 \Big(\frac{c_1^jT_{5-j}}{3^j j!} [M]\Big) z^j =\sum_{i=0}^5 a_i z^i.$$
So we get
$$a_5=\frac{1}{3^5 5!}c_1^5 [M]\,\,\,\mbox{and}\,\,\, a_3=\frac{1}{12\cdot 3^3 3!}(c_1^5+c_1^3c_2)[M].$$
On the other hand, in terms of the roots, $H(z)$ can be expressed as (\cite[Proposition 5.4]{S}):
$$H(z)= \alpha \Big(z+\frac{3}{2}\Big)\Big(z^2+3z+\frac{9}{4}-a\Big)(z+1)(z+2)=\sum_{i=0}^5 a_i z^i,$$
where $\alpha$ is a constant.
Since the $S^1$-action on $M$ is Hamiltonian,  
$$H(0)=a_0 = T_n(M) =1.$$ 
So 
$$\alpha = \frac{4}{3(9-4a)}.$$
From this expression, we get
$$a_5= \alpha = \frac{4}{3(9-4a)}\,\,\,\mbox{and}\,\,\, a_3=\frac{80+9-4a}{3(9-4a)}.$$
Comparing the two expressions of $a_5$ and $a_3$, we get the claims.
\end{proof}

\begin{remark}
In the proof of Proposition~\ref{hil}, we may obtain $a_4$ and $a_2$, but they will give the same information as 
$a_5$ and $a_3$.  From the two expressions of $H(z)$, we get 
$a_1=\frac{c_1^5+4c_1^3c_2+3c_1c_2^2+c_1^2c_3-c_1c_4}{3\cdot 720}[M]$ and
$a_1= \frac{72+13(9-4a)}{6(9-4a)}$ respectively.  Equating them and using what we obtain for $c_1^5$ and $c_1^3c_2$,  we have 
$$(3c_1c_2^2 + c_1^2c_3 - c_1c_4)[M] = 72 \frac{180+29(9-4a)}{9-4a}.$$
Later on, we will see that we can obtain the same information by using Propositions~\ref{chern} and \ref{hil}, see
Lemma~\ref{chern10} below. This remark  also applies  for the next two subsections.
\end{remark}

For dimension $10$, we state Proposition~\ref{chern} as follows.
\begin{lemma}\label{chern10}
Let $(M, \omega)$ be a compact Hamiltonian $S^1$-manifold of dimension $10$ with $6$ isolated fixed points.
Then we have the Chern number equalities
$$c_5[M] = 6,$$
$$c_1c_4 [M] = 90,$$
and
$$(c_1^2c_3  - c_1^3c_2 + 3c_1c_2^2)[M] = 1530.$$
\end{lemma}

In Proposition~\ref{hil},  we have a parameter $a$. If we fix a generator of the top cohomology group $H^{10}(M; \Z)$,  then we have  fixed Chern numbers $c_1^5[M]$ and  $c_1^3c_2 [M]$. Combining Lemma~\ref{chern10}, we get Lemma~\ref{c1234}.

\begin{lemma}\label{c1234}
Let $(M, \omega)$ be a compact  Hamiltonian $S^1$-manifold of dimension 10
with $6$ isolated fixed points. Assume $[\omega]\in H^2(M; \Z)$ is a primitive integral class
and $c_1(M)=3[\omega]$. If a generator of the top cohomology group $H^{10}(M; \Z)$ is
$$\alpha_5=\frac{[\omega]^5}{18},\,\,\, \Big( i.e., \int_M [\omega]^5 = 18,\Big)$$
then the following equalities on the top Chern class and on the Chern numbers hold:
$$c_5=6\alpha_5=\frac{[\omega]^5}{3},$$
\begin{equation}\label{c13c2}
 c_1^3c_2 [M] = 3^3\cdot 13 \cdot 3\,!,
\end{equation}
\begin{equation}\label{G2c1c4}
c_1c_4 [M] = 90, 
\end{equation}
and
\begin{equation}\label{G2mix}
(c_1^2c_3 + 3c_1c_2^2)[M] = 3636.
\end{equation}
\end{lemma}
\begin{proof}
By the assumption $c_1(M)=3[\omega]$ and  Proposition~\ref{hil}, we have
$$ 3^5 \int_M [\omega]^5 = \int_M c_1^5 = \frac{3^4 \cdot 4\cdot 5!}{9-4a}.$$
Then 
$$ \int_M [\omega]^5 = \frac{5\cdot 4^2\cdot 2}{9-4a}.$$
So $\int_M [\omega]^5 =18$ holds  if and only if  $\frac{1}{9-4a} = \frac{18}{5\cdot 4^2\cdot 2}$. By Proposition~\ref{hil} and Lemma~\ref{chern10}, we obtain the Chern class and Chern number equalities. 
\end{proof}

Now we can prove Theorem~\ref{G2ring+chern}.

\begin{proof}[Proof of Theorem~\ref{G2ring+chern}]
Assume a generator of the top cohomology group $H^{10}(M; \Z)$ is
$$\alpha_5=\frac{[\omega]^5}{18}. \,\,\,\,\Big( i.e., \int_M [\omega]^5 = 18.\Big)$$

(1) By Lemma~\ref{cohgroup}, for each $0\leq 2i\leq 10$, the degree $2i$ cohomology group of $M$ has only one generator, and the odd degree cohomology groups of $M$ are zero. 
Let $\{\alpha_i\}_{i=0}^5$ be a basis of the ring $H^*(M; \Z)$, where $\deg(\alpha_i)=2i$   and $\alpha_1=[\omega]$. By Poincar\'e duality,
$$\alpha_1\alpha_4=\alpha_5\,\,\,\mbox{and}\,\,\, \alpha_2\alpha_3 =\alpha_5.$$ 
Hence we can write the basis $\{\alpha_i\}_{i=0}^5$ as:
$$\alpha_0 = 1,\,\, \alpha_1=[\omega],\,\, \alpha_2=\frac{[\omega]^2}{l},\,\, \alpha_3=\frac{[\omega]^3}{l'}, \,\, \alpha_4=\frac{[\omega]^4}{18},\,\, \alpha_5=\frac{[\omega]^5}{18},$$
where $l, l'\in \N$ and $ll'=18$. Since $\alpha_1\alpha_2$ is an integral class, so it is an integer multiple of $\alpha_3$, hence
\begin{equation}\label{ll'}
ll'=18\,\,\,\mbox{and}\,\,\,  l\leq l'.
\end{equation}
Assume
$$c_2 = C_2\alpha_2, \,\,\,\mbox{where $C_2\in\Z$}.$$
Combining (\ref{c13c2}) in Lemma~\ref{c1234}, we have 
$$C_2 \frac{18}{l} = 6\cdot 13.$$
Since $C_2\in\Z$, $l$ and $l'$ satisfy (\ref{ll'}), we get
$$l=3, \,\,  l' = 6, \, \,\mbox{and}\,\,\, C_2 = 13.$$
We proved $(1)$. 

(2)  From the last part of (1), we get
   $$c_2 = 13\alpha_2.$$
By Lemma~\ref{c1234},
$$c_5 = 6 \alpha_5.$$
Assume
$$c_3 = C_3\alpha_3,\,\,\,\mbox{and}\,\,\, c_4 = C_4\alpha_4, \,\,\,\mbox{where $C_3, C_4\in \Z$}.$$
By (\ref{G2c1c4}) in  Lemma~\ref{c1234}, the fact $c_1=3\alpha_1$ and $\alpha_1\alpha_4=\alpha_5$, we get
$$C_4 = 30.$$
By (\ref{G2mix}) in Lemma~\ref{c1234}, we get
$$C_3 \frac{18}{l'} + C_2^2\frac{18}{l^2} = 404.$$
By the values of $l$, $l'$ and the $C_2$ above, we get
$$C_3 = 22.$$
We proved (2).
\end{proof}

\begin{remark}
Note that in Theorem~\ref{G2ring+chern}, to determine the integral cohomology ring $H^*(M; \Z)$, we only need
the data coming from Proposition~\ref{hil}, which relies on the material in Section 2. 
\end{remark}

\begin{remark}
Let $(M, \omega)$ be a compact Hamiltonian $S^1$-manifold of dimension 10 with 6 isolated fixed points, and
$[\omega] = x$ be a primitive integral class. By Lemma~\ref{range}, 
$$c_1 = k x  \,\,\,\mbox{with $k\in\{1, 2, 3, 4, 5, 6\}$}.$$
The cases for $c_1= 6 x$ and $c_1=5 x$ exist and are treated respectively in Sections 4.2 and 4.3.
By (\ref{G2c1c4}) in Lemma~\ref{c1234},
$$c_1 \neq 4x.$$
We do not know examples of the cases $c_1 = 2x$ and $c_1 = x$, and the method here is not enough to discuss these cases.
\end{remark}

\medskip

\subsection{When $\dim(M) =2n$ and  $c_1(M) = (n+1)[\omega]$}

\

\

In this part, we prove $(1)$, and $(2)$ for $\dim(M)\leq 10$ of Theorem~\ref{n+1}, which are given by Propositions~\ref{n+1ring} and \ref{n+1chern}. 

\

Note that to prove Proposition~\ref{n+1ring}, we only use the material in Section 2.
\begin{proposition}\label{n+1ring}
Let $(M, \omega)$ be a compact Hamiltonian $S^1$-manifold of dimension $2n$ with $n+1$ isolated fixed points.
Assume $x=[\omega]\in H^2(M; \Z)$ is a primitive integral class and $c_1(M) = (n+1)x$.
Then 
$$H^*(M;\Z) = \Z[x]/x^{n+1} \,\,\,\mbox{as a ring},$$
and the second Chern class of $M$ is
$$c_2 =\frac{n(n+1)}{2} x^2.$$
\end{proposition}

\begin{proof}
By (\ref{Hilbert}), the Hilbert polynomial of $M$ is
$$H(z)=\sum_{j=0}^n \Big(\frac{c_1^jT_{n-j}}{(n+1)^j j!} [M]\Big) z^j = \sum_{j=0}^n a_j z^j.$$
From this, we get
$$a_n = \frac{c_1^n}{(n+1)^n n!} [M] \,\,\,\mbox{and}\,\,\, a_{n-2}=\frac{c_1^n + c_1^{n-2}c_2}{12(n+1)^{n-2} (n-2)!}[M].$$
In terms of the roots of $H(z)$, we have (see \cite[Proposition 5.1]{S})  
$$H(z) = H_{\CP^n}(z) = \frac{1}{n!}\prod_{i=1}^n (z+i)= \sum_{j=0}^n a_j z^j.$$
From this, we get 
$$a_i= \frac{1}{n!}\sigma_{n-i}(1, 2, \cdots, n), \,\,\, \forall\,\,\,  i = 0, 1, \cdots, n,$$
where $\sigma_i (1, 2, \cdots, n)$ denotes the $i$-th elementary symmetric polynomial in $1, 2, \cdots, n$.
 From the two expressions of $a_n$ and $a_{n-2}$,  we get
\begin{equation}\label{c1n}
c_1^n[M] = (n+1)^n,
\end{equation}
and
\begin{equation}\label{c1n-2}
c_1^{n-2}c_2[M] = \frac{n(n+1)^{n-1}}{2}.
\end{equation}
The assumption $c_1=(n+1)x$ and (\ref{c1n}) give
\begin{equation}\label{omn.n+1}
 x^n [M] = 1,
\end{equation} 
i.e., $x^n = [\omega]^n$ is a generator of $H^{2n}(M; \Z)$. By Lemma~\ref{cohgroup} and Poincar\'e duality, we get the generators of the cohomology groups of the ring $H^*(M; \Z)$:
$$1, \,\, x,\,\, x^2,\,\, \cdots,\,\, x^n.$$ 
So $$H^*(M; \Z) = \Z[x]/x^{n+1}\,\,\,\mbox{as a ring}.$$
Since $x^2 = [\omega]^2$ is a degree $4$ generator, we may let $c_2 = C_2x^2$ with $C_2\in\Z$. Then (\ref{c1n-2}) and (\ref{omn.n+1}) give  the second Chern class of $M$ as claimed in the proposition.
\end{proof}

Next, for $\dim(M)\leq 10$, using only Propositions~\ref{n+1ring} and \ref{chern}, we can obtain the total Chern class of the manifold $M$.

\begin{proposition}\label{n+1chern}
Let $(M, \omega)$ be a compact Hamiltonian $S^1$-manifold of dimension $2n$ with $n+1$ isolated fixed points.
Assume $x=[\omega]\in H^2(M; \Z)$ is a primitive integral class and $c_1(M) = (n+1)x$. 
For $\dim(M)\leq 10$, we obtain the total Chern class of $M:$
$$c(M) = (1+x)^{n+1}.$$
\end{proposition}

\begin{proof}
For $\dim(M)=2$, the claim is trivial. For $\dim(M)=4$, we have $c_1$, and we have $c_2$ in 
Proposition~\ref{n+1ring}, so the claim holds.

By Proposition~\ref{n+1ring}, for any dimension $2n$, we have 
$$H^*(M;\Z) = \Z[x]/x^{n+1} \,\,\,\mbox{as a ring}.$$
By Proposition~\ref{chern} and the fact that $x^n$ is a top degree generator, we obtain the top Chern class:
$$c_n = (n+1)x^n.$$
Together with $c_1$ and the $c_2$ in Proposition~\ref{n+1ring}, for $\dim(M)\leq 6$, we have the claimed result.

Now assume $\dim(M) = 8$. By Proposition~\ref{chern},
$$c_1c_3 [M] = 50.$$
From this equality, $c_1=5x$,  the fact that $x^3$ and $x^5$ are degree 6 and degree 10 generators, we get
$$c_3 = 10 x^3.$$
Together with the $c_2$ in Proposition~\ref{n+1ring} and the above $c_4$, we obtain the claim for dimension 8.

Next assume $\dim(M)=10$. By Proposition~\ref{n+1ring}, we know
$$c_2 = 15x^2.$$
By Lemma~\ref{chern10}, the fact that $x^3$, $x^4$ and $x^5$ are respectively the degree 6, degree 8 and degree 10 generators, we get
$$c_4 = 15x^4, \,\,\,\mbox{and}\,\,\, c_3 = 20x^3.$$
Together with the top Chern class $c_5$ above, we get the claim for dimension 10.
\end{proof}

\subsection{When $\dim(M) =2n$ and $c_1(M) =n[\omega]$}      

\

\

In this part,  we prove $(1)$, and $(2)$ for $\dim(M)\leq 10$ of Theorem~\ref{n}, which are given by Propositions~\ref{nring} and \ref{nchern}. 

\

To prove Proposition~\ref{nring}, we only use the material in Section 2.
\begin{proposition}\label{nring}
Let $(M, \omega)$ be a compact Hamiltonian $S^1$-manifold of dimension $2n$ with $n+1$ isolated fixed points.
Assume $x=[\omega]\in H^2(M; \Z)$ is a primitive integral class and $c_1(M) = nx$.
Then $n\geq 3$ is odd,  
$$H^*(M;\Z) = \Z(x, y)/(x^{n+1}, 2y-x^{\frac{n+1}{2}}) \,\,\,\mbox{as a ring},$$
where $\deg(y) = n+1$,  and the second Chern class of $M$ is
$$c_2 = \frac{n^2 -n +2}{2} x^2.$$
\end{proposition}

\begin{proof}
By (\ref{Hilbert}), the Hilbert polynomial of $M$ is 
$$H(z)=\sum_{j=0}^n \Big(\frac{c_1^jT_{n-j}}{n^j j!} [M]\Big) z^j = \sum_{j=0}^n a_j z^j.$$
From this, we get
$$a_n = \frac{c_1^n}{n^n n!} [M], \,\,\,\mbox{and}\,\,\, a_{n-2}=\frac{c_1^n + c_1^{n-2}c_2}{12n^{n-2} (n-2)!} [M].$$
In terms of the roots, $H(z)$ can be written as (\cite[Proposition 5.2]{S}):  
$$H(z) = \frac{2}{n!}\Big(z+\frac{n}{2}\Big)\prod_{j=1}^{n-1}(z+j) = \sum_{j=0}^n a_j z^j.$$
Fom this, we get
$$a_n = \frac{2}{n!}, \,\,\,\mbox{and}\,\,\,  a_{n-2}= \frac{3n^2-n+2}{12(n-2)!}.$$
From the two expressions of the $a_n$ and $a_{n-2}$, we get
\begin{equation}\label{nc1n}
c_1^n [M] = 2n^n,
\end{equation}
and
\begin{equation}\label{nc1n-2}
c_1^{n-2}c_2[M] = n^{n-2}(n^2-n+2).
\end{equation}
By the assumption $c_1 = nx$ and (\ref{nc1n}), we get
$$ x^n[M] = 2,$$
i.e., the generator of the top cohomology group $H^{2n}(M; \Z)$ is $\frac{x^n}{2}$.
By Lemma~\ref{cohgroup},  for each $0\leq 2i\leq 2n$, the degree $2i$ cohomology group of $M$ has only one generator, and the odd degree cohomology groups of $M$ are zero.  If $\{\alpha_i\}_{i=0}^n$ is a basis of  $H^*(M; \Z)$, where $\deg(\alpha_i)=2i$, by Poincar\'e duality, 
$$\alpha_i\alpha_{n-i} = \alpha_n = \frac{x^n}{2},\,\,\,\forall \,\,\, 0\leq i\leq n.$$
We know $\alpha_1 = [\omega] = x\in H^2(M; \Z)$, so the generator of $H^{2n-2}(M; \Z)$ is $\frac{x^{n-1}}{2}$. Since for any $i, j$, $\alpha_i\alpha_j= l\alpha_{i+j}$ for some $l\in\Z$, the generators of the cohomology groups $H^{2i}(M; \Z)$ for $0\leq 2i\leq 2n$ are:
$$1, \,\,x,\,\, x^2,\,\, \cdots,\,\, x^{\frac{n-1}{2}},\,\, \frac{1}{2}x^{\frac{n+1}{2}},\,\, \cdots,\,\, \frac{1}{2}x^{n-1},\,\, \frac{1}{2}x^n.$$
So $n\geq 3$ is odd; let $y = \frac{1}{2}x^{\frac{n+1}{2}}$, then as a ring,
$$H^*(M; \Z) = \Z(x, y)/(x^{n+1}, 2y-x^{\frac{n+1}{2}}).$$
By this ring structure, $c_1=nx$, and (\ref{nc1n-2}), we get the second Chern class of $M$:
$$c_2 = \frac{n^2 -n +2}{2} x^2.$$
\end{proof}

Next, for $\dim(M)\leq 10$, using Propositions~\ref{nring} and \ref{chern}, we obtain the total Chern class of the manifold $M$.

\begin{proposition}\label{nchern}
Let $(M, \omega)$ be a compact Hamiltonian $S^1$-manifold of dimension $2n$ with $n+1$ isolated fixed points.
Assume $x=[\omega]\in H^2(M; \Z)$ is a primitive integral class and $c_1(M) = nx$. For $\dim(M)\leq 10$,
we obtain the total Chern class of $M:$
$$c(M) = \frac{(1+x)^{n+2}}{1+2x}.$$
\end{proposition}

\begin{proof}
By Proposition~\ref{nring}, $n\geq 3$ is odd,   the generators of the integral cohomology groups of $M$ are
$$1, \,\,x,\,\, x^2,\,\, \cdots,\,\, x^{\frac{n-1}{2}},\,\, \frac{1}{2}x^{\frac{n+1}{2}},\,\, \cdots,\,\, \frac{1}{2}x^{n-1},\,\, \frac{1}{2}x^n,$$                                                             
and the second Chern class of $M$ is
$$c_2 = \frac{n^2 -n +2}{2} x^2.$$
By Proposition~\ref{chern}, the top Chern class of $M$ is
$$ c_n = (n+1)\frac{x^n}{2}.$$

If $\dim(M)=6$, i.e., $n=3$, the claim of the proposition follows.

Now assume $\dim(M)=10$, i.e., $n=5$.
Writing a Chern class as an integer multiple of a generator in the corresponding degree, using Lemma~\ref{chern10},   and using the fact $x^5 [M] = 2$, we get the remaining Chern classes
$$c_4 = 9x^4,\,\,\,\mbox{and}\,\,\, c_3 = 13x^3.$$
\end{proof}

\subsection{When $\dim(M)=2, 4, 6, 8$}
\

\

Let $(M, \omega)$ be a compact Hamiltonian $S^1$-manifold with minimal isolated fixed points, and 
$x = [\omega]$ be a primitive integral class.

\medskip

Let $\dim(M)=2$. Then there are $2$ fixed points. By the method we described, it is easy to see that $M$ can only be $\CP^1$.

\medskip

Let $\dim(M) = 4$. Then there are 3 fixed points. By Lemma~\ref{range}, 
$$c_1 = k x \,\,\,\mbox{with $k\in \{1, 2, 3\}$}.$$
Let $\{\alpha_i\}_{i=0}^2$ be a basis  of $H^*(M; \Z)$, where $\alpha_1 = x = [\omega]$. By Poincar\'e duality, $\alpha_1^2=\alpha_2$. So the basis of $H^*(M; \Z)$ is
$$1, \,\, x, \,\, x^2.$$
By Proposition~\ref{chern}, we have
$$c_1^2[M] = 9 \,\,\,\mbox{and}\,\,\,  c_2[M] = 3.$$
The basis above and these Chern numbers yield the total Chern class of $M$:
$$c(M) = 1 + 3 x + 3 x^2 = (1+x)^3.$$
Hence in dimension 4, $M$ can only have the same integral cohomology ring and total Chern class as $\CP^2$.

\medskip

Now let $\dim(M)=6$. Then there are $4$ fixed points. By Lemma~\ref{range}, 
$$c_1 = k x \,\,\,\mbox{with $k\in \{1, 2, 3, 4\}$}.$$
The cases $c_1=4x$ and $c_1=3x$ are respectively treated in Sections 4.2 and 4.3. They respectively correspond to the integral cohomology ring and total Chern class of $\CP^3$ and of $\Tilde G_2(\R^5)$.

Now assume $c_1= 2x$. Let $\{\alpha_i\}_{i=0}^3$ be a basis of $H^*(M; \Z)$, where $\alpha_1 = x$. Then
$\alpha_1\alpha_2=\alpha_3$ by Poincar\'e duality. This basis and the Chern numbers $c_1c_2 [M]= 24$  and
$c_3[M] = 4$ given by Proposition~\ref{chern} yield the total Chern class of $M$:
$$c(M) = 1 + 2\alpha_1 + 12\alpha_2 + 4\alpha_3.$$

Similarly, if  $c_1 = x$, for a basis $\{\alpha_i\}_{i=0}^3$ of $H^*(M; \Z)$ with $\alpha_1 = x$,  the total Chern class of $M$ can be written:
$$c(M) = 1 + \alpha_1 + 24\alpha_2 + 4\alpha_3.$$

By using only the method here, we can not determine the basis $\{\alpha_i\}_{i=0}^3$ of $H^*(M; \Z)$ for 
the cases $c_1=2x$ and $c_1=x$. They are independantly determined in \cite{T}, and in \cite{L3} --- one considers the weights of the circle action. In fact, when $c_1=2x$, the basis of $H^*(M; \Z)$ is
$$1, \,\,x,\,\, \frac{1}{5}x^2,\,\, \frac{1}{5}x^3;$$ 
and when $c_1=x$, the basis of $H^*(M; \Z)$ is
$$1, \,\, x, \,\, \frac{1}{22}x^2,\,\, \frac{1}{22}x^3.$$
Manifolds with these two cases of integral cohomology rings and total Chern classes exist, they are called $V_5$ and $V_{22}$, and they are unique up to $S^1$-equivariant symplectomorphism (\cite{M}).

\medskip
 
Now let $\dim(M)=8$. Then there are 5 fixed points.
It is known that in this dimension, $M$ can only have the same integral cohomology ring and total Chern class as $\CP^4$ (see \cite{GS, JT}). With the method of this work, a lot of the previous arguments  can be simplified, while still some mathematical argument needs to go through in order to give a more direct proof for this dimension.


\begin{thebibliography}{99}
\bibitem {AS} M. F. Atiyah and I. M. Singer, {\em The index of Elliptic operators, III}, Ann. of Math.(2) {\bf 87} (1968), 546-604.
\bibitem{GS} L. Godinho and S. Sabatini, {\em New tools for classifying Hamiltonian circle actions with isolated fixed points}, Foundations in Computational Mathematics, 14(2014), 791-860. 
\bibitem{H} A. Hattori, {\em $S^1$-actions on unitary manifolds and quasi-ample line bundles}, J. Fac. Sci. Univ. Tokyo Sect. IA Math., {\bf 31} (3), 433-486 (1984).
\bibitem{Hi} F. Hirzebruch, {\em Topological methods in algebraic geometry}, 3rd ed., Springer, Berlin, 1966.
 \bibitem{JT} D. Jang and S. Tolman,  {\em Hamiltonian circle actions on eight dimensional manifolds with minimal fixed sets},  Transformation groups, vol. {\bf 22}, no. 2, 2017, 353-359.
\bibitem{KO} S. Kobayashi and T. Ochiai, {\em Charaterizations of complex projective spaces and hyperquadrics}, 
J. of Math. of Kyoto Univ., {\bf 13}, no. 1 (1973), 31-47.
\bibitem{L1}  H. Li, {\em Hamiltonian circle actions with minimal isolated fixed points}, Math. Z., 2023, 304:33.
\bibitem{L2} H. Li,  {\em Hamiltonian $S^1$-manifolds which are like a coadjoint orbit of $G_2$},
 arXiv:2403.01825.
\bibitem{L3} H. Li, {\em Revisit Hamiltonian $S^1$-manifolds of dimension 6 with 4 fixed 
points}, Journal of Geometry and Physics 213 (2025), 105489.
\bibitem{LP1} P. Li, {\em The rigidity of Dolbeault-type operators and symplectic circle actions}, Proc. of the Ameri
Math. Soc., vol 140, no 6, 2012, 1987-1995.
\bibitem{LP2} P. Li, {\em K\"ahler hyperbolic manifolds and Chern number inequalities}, Trans. Ameri. Math. Soc., 
vol 372, no 10, 2019, 6853-6868.
\bibitem{LW} A. S. Libgober and J. W. Wood, {\em Uniqueness of the complex structure on K\"ahler manifolds of certain homotopy types}, J. Differential Geom. {\bf 32} (1990), no. 1, 139-154.
\bibitem{M} D. McDuff, {\em Some $6$-dimensional Hamiltonian $S^1$ manifolds}, J. of Topology, {\bf 2} (2009), no. 3, 589-623.
\bibitem{NR} M. S. Narasimhan and S. Ramanan, {\em Generalized Prym varieties as fixed points}, J. Indian Math. Soc. (N. S.) {\bf 39} (1975), 1-19.
\bibitem{S} S. Sabatini,  {\em On the Chern numbers and the Hilbert polynomial of an almost complex manifold with a circle action}, Communications in Contemporary Mathematics, 19, No. 04 (2017).
\bibitem{Sa96} S. M. Salamon, {\em On the cohomology of K\"ahler and hyper-K\"ahler manifolds}, Topology {\bf 35}
(1996), no. 1, 137-155.
\bibitem{Sa93} S. M. Salamon, {\em Cohomology of K\"ahler manifolds with $c_1 = 0$}, Manifolds and geometry (Pisa, 1993), Sympos. Math., XXXVI, Cambridge Univ. Press, Cambridge, England, 1996, pp. 294-310.
\bibitem{T} S. Tolman, {\em On a symplectic generalization of Petrie's
conjecture},  Trans. Amer. Math. Soc., {\bf 362} (2010), 3963-3996.
\end{thebibliography}
\end{document}